\documentclass[11pt]{amsart}
\usepackage[a4paper,inner=3cm,outer=3cm,top=3cm,bottom=3cm]{geometry}
\usepackage{amssymb}
\usepackage{amsmath}
\usepackage{amsthm}
\usepackage{mathtools}
\usepackage{bbm}
\usepackage{enumitem}
\usepackage{lmodern}
\usepackage[usenames,dvipsnames]{color}
\usepackage{hyperref}
\hypersetup{
 colorlinks,
 linkcolor={red!50!black},
 citecolor={blue!50!black},
 urlcolor={blue!80!black}
}
\usepackage[sort, capitalize]{cleveref}
\usepackage{subcaption}
\usepackage{graphicx}
\usepackage{pgfplots}
\usepackage{tikz,tikz-3dplot,tikz-cd}
\usetikzlibrary{shapes.misc}
\usetikzlibrary{arrows,decorations.markings,backgrounds,arrows.meta}
\usepackage{xifthen}
\usepackage{ifthen}
\usepackage{xparse}
\usepackage{xspace}
\usepackage{listofitems}
\usepackage{makecell}
\usepackage{xfrac}
\usepackage{float}

\theoremstyle{definition}
\newtheorem{theorem}{Theorem}[section]
\newtheorem{proposition}[theorem]{Proposition}

\newtheorem{lemma}[theorem]{Lemma}

\newtheorem{definition}[theorem]{Definition}

\newtheorem{remark}[theorem]{Remark}

\newtheorem*{fact*}{Fact}

\newtheorem*{theorem*}{Theorem}

\newcommand{\ZZ}{{\mathbb{Z}}}

\newcommand{\PP}{{\mathbb{P}}}

\newcommand{\mm}{\mathfrak{m}}

\renewcommand{\O}{\mathcal{O}}

\newcommand{\kk}{\mathbbm{k}}
\newcommand{\GG}{\mathbb{G}}

\DeclareMathOperator{\Sym}{Sym}

\DeclareMathOperator{\Spec}{Spec}
\DeclareMathOperator{\Proj}{Proj}

\DeclareMathOperator{\Disc}{Disc}
\DeclareMathOperator{\Frac}{Frac}
\DeclareMathOperator{\ord}{ord}

\title[Characteristic Numbers]{Characteristic Numbers for Cubics, Quartics and Quintics via Weighted Blow-ups}
\date{}

\author[A.\,Kretschmer]{Andreas Kretschmer}
\address[A.\,Kretschmer]{Humboldt-Universität zu Berlin, Germany}
\email{andreas.kretschmer@hu-berlin.de}

\begin{document}
\maketitle
\setlength{\parindent}{0pt}
\nocite{*}
\vspace*{-2.5em}
\begin{abstract}
	We compute the characteristic numbers of smooth cubic and quartic hypersurfaces, in principle in any dimension, passing through $a$ general points and tangent to $b$ general lines. In addition, we take the opportunity to announce the characteristic numbers for smooth plane quintics, the proof of which shall follow. These are achieved by (full or partial) principalizations of the excess locus created by the tangency conditions via a sequence of weighted blow-ups in explicit smooth centers. Two weighted blow-ups suffice for cubics; quartics can be resolved by seven.
	For cubics and quartics, the resolutions are indifferent to the dimension of the ambient projective space and are natural enough that they can be viewed as providing a notion of ``$1$-complete'' cubics and quartics, in analogy to the complete quadrics. In the case of quartic plane curves, our results confirm the 19th century predictions of Zeuthen and give a simpler alternative to their first rigorous proof by Vakil. In the case of cubics, our approach simplifies both the variety of complete plane cubics due to Aluffi and Sterz as well as its generalization to higher dimensions by Belotti, Danelon, Fevola and the author. To my knowledge, characteristic numbers for cubic hypersurfaces of dimension $\geq 3$ have only appeared so far in the author's thesis. The characteristic numbers for quartic hypersurfaces of dimension $\geq 2$ seem to be new, as well as most of the non-trivial characteristic numbers for plane quintics.
\end{abstract}
\vspace*{2em}

Characteristic numbers are often hard to compute. This is perhaps best evidenced by the fact that Steiner, in one of the earliest instances of a characteristic number computation, the problem of five conics that still bears his name, initially got the answer wrong \cite{Steiner1848FalseConics}. There are not, as Bézout's theorem suggests, $6^5 = 7776$ smooth conics tangent to five given conics in the plane but famously only $3264$ \cite{chasles1864determination,schubert1879kalkul,EisenbudHarris}. The issue is that we are dealing with an excess intersection problem here: The linear system of all the degree $6$ forms on the $\PP^5$ of conics which encode tangency to some given conic has basepoints. In this case, the base locus is the second Veronese surface of double lines. Blowing it up yields the space of complete conics on which Steiner's problem can be solved correctly.
More generally, we may consider the family of smooth quadrics in $\PP^n$ and ask how many are tangent to $\binom{n+2}{2}-1$ given varieties in general position. An essentially complete solution to these problems is given by the space of complete quadrics and its intersection theory \cite{vainsencher1982schubert}, constructed as a sequence of blow-ups of the projective space of quadrics in smooth centers, namely the proper transforms of the rank loci.

When it comes to higher degree hypersurfaces, far less is known. The only cases of smooth degree $d > 2$ hypersurfaces for which all characteristic numbers are known are plane cubics \cite{Sterz1986Beruehrungsvervollstaendigung,kleiman1986cuspidal,kleiman1988nodal,kleiman1991smooth,Aluffi:1990,vakil1999characteristic}, confirming the 19th century predictions in \cite{maillard1871recherches,Zeuthen1872Cubics}, and plane quartics \cite{vakil1999characteristic}, confirming \cite{zeuthen1873almindelige} (partial results had been achieved in \cite{van1991characteristic,aluffi1991some,Aluffi1992Two}). For higher degree plane curves, partial results have been achieved, for instance, by Aluffi \cite{aluffi1991some,Aluffi1992Two}, but to my knowledge no complete list was known even in degree~$5$. More generally, in fact, apart from quadrics almost all families for which any non-trivial characteristic numbers are known are families of \emph{curves}.

\smallskip
Beyond the classical space of complete quadrics \cite{vainsencher1982schubert}, it seems that the work of Coskun \cite{Coskun2006Scrolls,Coskun2006DelPezzo}, computing incidence-only characteristic numbers for rational normal surface scrolls and del Pezzo surfaces, was the first result leaving the realm of curves. To my knowledge, the second such attempt, computing the characteristic numbers for cubic surfaces involving point-incidence and line-tangency conditions, was carried out more recently by Belotti, Danelon, Fevola and the author \cite{CompleteCubics}.
More precisely, in \cite{CompleteCubics} the authors count the number of smooth cubic surfaces in $\PP^3$ passing through $a$ general points and tangent to $b = 19-a$ general lines by constructing a ``$1$-complete'' variety of cubic hypersurfaces via a sequence of five (ordinary) blow-ups, generalizing Aluffi's variety of complete plane cubics \cite{Aluffi:1990} to arbitrary dimensions.

The purpose of this note is to extend these results in several directions and simplify some known ones. We consider the characteristic numbers problem for degree~$d$ hypersurfaces in~$\PP^n$ counting point and line conditions as above. We provide, in principle, the characteristic numbers of this type for smooth cubic and quartic hypersurfaces of any dimension. For cubics, the intersection calculus simplifies enough that we can even give two relatively simple generating functions whose coefficients combine to yield the characteristic numbers in a direct way. I am not aware of a similarly simple formula for quartics but for reasonably small values of $n$ an explicit computation remains feasible; here we only print the numbers for smooth quartic surfaces. We also announce, without proof, the characteristic numbers of smooth plane quintics. These numerical results are given in Section~\ref{section:CharacteristicNumbers}. The detailed intersection-theoretic computations for cubics and quartics shall follow, as well as the complete argument for plane quintics.

This note contains the geometric principalization constructions for cubics and quartics as well as most of the foundational results used for quintics. The main geometric insight of this paper is that one may construct explicit weighted blow-ups \cite{QuekRydh,Abramovich,WlodarczykFunctorial} that are well-adapted for principalizing the base scheme created by the tangency conditions with respect to lines. The main idea comes down to the fact that the discriminant of a univariate degree $d$ polynomial is homogeneous with respect to two different gradings, the more interesting of which comes from rescaling the roots. Our entire geometric construction is mostly just a reflection on this simple observation.

In addition, results of this paper confirm an expectation that I held for some time: that the complexity of the characteristic numbers problem is not truly governed by $n$ but mostly only by $d$, at least once $n$ is large enough. A general proof of this expectation, and in fact a rigorous formulation of the conjecture, remain to be found. I plan to investigate this further in the near future.

\subsection*{Statement on the use of AI}
The basis for this project stems from my previous work on characteristic numbers for cubics \cite{CompleteCubics,KretschmerThesis} and the mentioned intuition that has built over the last years. However, during the last couple of months I have talked about most of the essential points in this project to several different models of chatGPT and this has significantly influenced how I think about the problem and how I wrote this paper. Of course, I take full responsibility for all the results and proofs presented here.

\section{Preliminaries}\label{section:Preliminaries}
Let $n \geq 2$ and $d \geq 3$ be integers and $\kk$ an algebraically closed field of characteristic zero or~$> d$. Let $V$ be a $\kk$-vector space of dimension~$n+1$ and $X_0 \coloneqq \PP(\Sym^d V^\vee)$ the projective space of degree~$d$ forms; $X_0$ is also isomorphic to the Hilbert scheme of degree~$d$ hypersurfaces in $\PP(V)$. We have the tautological global section
\begin{equation*}
	F_0 \in H^0(X_0, \Sym^d(V^\vee) \otimes_{\kk} \O_{X_0}(1)),
\end{equation*}
defining the tautological line subbundle  $F_0 \colon \O_{X_0}(-1) \hookrightarrow \Sym^d(V^\vee) \otimes \O_{X_0}$.

\subsection{The base scheme}
For a line $\ell \subseteq \PP(V)$, let $L_\ell \subseteq X_0$ denote the variety of all degree~$d$ forms $f$ tangent to $\ell$, i.e., $f|_\ell$, considered as univariate (or homogeneous bivariate) degree $d$ form has vanishing discriminant. It follows from the classical theory of univariate discriminants that $L_\ell$ is an integral hypersurface in $X_0$ of degree $2(d-1)$. For a point $p \in \PP(V)$, let $H_p \subseteq X_0$ be the hyperplane of all degree $d$ forms vanishing at $p$. We also call $H_p$ a \emph{point condition} and $L_\ell$ a \emph{line condition}. Since no nonzero degree $d$ form vanishes at every point, $\bigcap_p H_p = \emptyset$, i.e., the linear system of point conditions has no base locus. So for any (irreducible) subvariety $Z \subseteq X_0$ and general choices of $n_p$ points $p_i$, the intersection $Z \cap \bigcap_i H_{p_i}$ has codimension $n_p$ in $Z$. The same is not true for the line conditions. Indeed, as sets, $\bigcap_\ell L_\ell = \{[f] \in X_0 \colon f = g^2h \}$ consists precisely of all \emph{non-reduced} degree $d$ forms as a Bertini argument shows \cite{CompleteCubics}. This set decomposes further into \emph{factorization strata} (or \emph{factorization loci}), i.e., sets of the form $\{\prod_i f_i^{e_i}\} \subseteq X_0$ in which the $f_i$ vary in the space of degree $d_i$ forms on $V$, $\sum_i e_i d_i = d$ and at least one $e_i$ is $> 1$. The scheme-theoretic intersection $\bigcap_\ell L_\ell$ is usually not reduced for $d \geq 3$ and $n \geq 2$ and has embedded components over successively deeper factorization strata. The scheme-theoretic intersection $\bigcap_\ell L_\ell$ is the base scheme of the linear system given by all line conditions. Its ideal sheaf $\mathcal{I}_d$ is the one associated to the ideal
\begin{equation*}
	I_d \coloneqq (\Disc(F_0|_\ell) \ | \ \ell \subseteq \PP(V)) \subseteq \Sym(\Sym^d(V)),
\end{equation*}
where $\Disc(F_0|_\ell)$ is the discriminant of the homogeneous bivariate polynomial $F_0|_\ell$ viewed as having coefficients in $H^0(\O_{X_0}(1)) = \Sym^d(V^\vee)$. Writing $\ell = \PP(W)$ for some $2$-dimensional subspace $W \subseteq V$, the restriction $F_0|_\ell$ is formally the image of $F_0$ in $\Sym^d(W^\vee) \otimes H^0(\O_{X_0}(1))$ under the map induced by $\Sym^d(V^\vee) \rightarrow \Sym^d(W^\vee)$.

\subsection{Tautological sections}
Fix any $v \in V \setminus \{0\}$ and let $X_0^v \coloneqq \{[f] \in X_0\colon f(v) = 1\}$ be the standard affine space chart. We first introduce convenient coordinates for the first weighted blow-up.
Let $H \coloneqq \ker(v) \subseteq V^\vee$ be the set of linear forms vanishing at $v$ and $L_0$ a fixed linear form with $L_0(v) = 1$. Then every $f \in X_0^v$ can be uniquely written as
\begin{equation*}
	f = (L_0 + h)^d + (L_0 + h)^{d-2} A_2 + (L_0 + h)^{d-3} A_3 + \ldots + A_d
\end{equation*}
with $h \in H$ and $A_i \in \Sym^i(H)$. Indeed, expanding this expression, the coefficient of $L_0^{d-1}$ is $dh$ which recovers $h$ uniquely by our assumptions on $\mathrm{char}(\kk)$. Moreover, the coefficient of $L_0^{d-i}$ has the shape $A_i + p_i(h,A_2,\ldots,A_{i-1})$ for all $i \geq 3$ and polynomials $p_i$ with integer coefficients, constituting a triangular change of variables between $(h,A_2,\ldots,A_d)$ and the coefficients of the powers of $L_0$. In other words, this gives an isomorphism of affine spaces
\begin{align*}
	H \times \Sym^2(H) \times \cdots \times \Sym^d(H) &\xlongrightarrow{\sim} X_0^v, \\
	(h,A_2,\ldots,A_d) \ &\longmapsto \ f.
\end{align*}
We may consider $\Sym^i(H)$ for $1 \leq i \leq d$ both as a $\kk$-vector space and as the corresponding affine scheme over $\kk$. In this way, we may view $h$ and the $A_i$ also as the tautological sections in $\Sym^i(H) \otimes_{\kk} H^0(\O_{\Sym^i(H)})$. Writing $L \coloneqq L_0 + h$, we may in addition exchange $h$ for $L$ here, thus viewing $L$ as the corresponding tautological section in $V^\vee \otimes H^0(\O_{V^\vee})$. Evaluating in the first argument only, $L$ still has the property $L(v) = 1 \in H^0(\O_{V^\vee})$. Continuing to write $F_0$ for its restriction to $X_0^v$, the above isomorphism shows
\begin{equation}\label{eq:F_0Preliminary}
	F_0 = L^d + L^{d-2} A_2 + \ldots + A_d \in \Sym^d(V^\vee) \otimes H^0(\O_{X_0^v}),
\end{equation}
where multiplication is performed in both arguments simultaneously.

\subsection{Forgetting the lines}
Restrict the base ideal $I_d$ to our affine space chart $X_0^v$. We will prove below that the a priori smaller ideal $I_d^v \subseteq I_d|_{X_0^v}$ generated only by the discriminants $\Disc(F_0|_\ell)$ where $\ell$ \emph{passes through $[v] \in \PP(V)$} has the same integral closure as $I_d|_{X_0^v}$. This makes the two ideals interchangeable for principalization purposes. For any such line $\ell$, let $[w]$ be the unique intersection point of $\ell$ with $\PP(H) \subseteq \PP(V)$ and fix a basis $h_1, \ldots, h_n$ of $H$. The affine cone over $\ell$ is parametrized by $xv+yw$, $x,y \in \kk$. Restricting to $\ell$ gives
\begin{align*}
	F_0|_\ell &= L(xv+yw)^d + \sum_{i = 2}^d L(xv+yw)^{d-i} A_i(h_1(xv+yw), \ldots, h_n(xv+yw)) \\
	&= (x + yL_0(w))^d + \sum_{i = 2}^d A_i(h_1(w), \ldots, h_n(w)) (x + yL_0(w))^{d-i} y^i.
\end{align*}
The linear transformation $(x,y) \mapsto (x-L_0(w)y,y)$ has determinant~$1$, so the discriminant of $F_0|_\ell$ equals the discriminant of the univariate polynomial
\begin{equation*}
	x^d + \sum_{i = 2}^d A_i(h_1(w), \ldots h_n(w)) x^{d-i}.
\end{equation*}
The linear map $H \rightarrow H, \ w \mapsto (h_1(w), \ldots, h_n(w))$ is an isomorphism, and every nonzero $w \in H$ is realized by the unique line $\ell$ through $[v]$ and $[w]$. Hence, the discriminant ideal $I_d^v$ is precisely the \emph{content ideal} of the discriminant of the single univariate polynomial
\begin{equation}\label{eq:contentDiscriminant}
	x^d + \sum_{i = 2}^d A_i(h_1, \ldots h_n) x^{d-i}
\end{equation}
in the variable $x$ with coefficients in the ring $R[h_1, \ldots, h_n] = \Sym(H) \otimes_{\kk} R$, where now $h_1, \ldots, h_n$ are viewed as independent formal variables and $R \coloneqq H^0(\O_{X_0^v})$. Here, the \emph{content ideal} of an element in $R[h_1, \ldots, h_n]$ is the ideal of $R$ generated by the coefficients of all occurring monomials in the $h_i$. This does not depend on the chosen basis of $H$. More generally, under any $R$-algebra automorphism of $R[h_1, \ldots, h_n]$, the content ideal of an element agrees with that of its image because the coefficients of the image element are $R$-linear combinations of the old coefficients and vice versa.

\begin{lemma}\label{lemma:integralClosure}
	The ideals $I_d^v$ and $I_d|_{X_0^v}$ have the same integral closures in $R$.
\end{lemma}

\begin{proof}
	Set $J \coloneqq I_d|_{X_0^v}$ and $J_v \coloneqq I_d^v$. We first observe that, for every point $[f] \in X_0$, we have $J \O_{X_0, [f]} = (\sum_{f(v) \neq 0} J_v) \O_{X_0, [f]}$. By noetherianity, finitely many summands suffice. Since $R$ is a polynomial ring over $\kk$, to prove equality of integral closures it suffices to show that the order in any given DVR $S$ with $R \subseteq S \subseteq \Frac(R)$ agrees for both ideals. Since the order of a finite sum of ideals is the minimum of their individual orders, it is therefore enough to show that, for a fixed DVR $S$ centered at $[f] \in X_0^v \cap X_0^{v'}$, we have $\ord(J_v) = \ord(J_{v'})$. We only need to prove that $\ord(J_v)$ can be expressed independently of $v$. First of all, since $J_v$ is the content ideal of $\Disc_x(P)$ where $P$ is the polynomial in \eqref{eq:contentDiscriminant}, $\ord(J_v) = \ord(\Disc(P_S))$, where $P_S \in S[h_1, \ldots, h_n][x]$ is the pullback to $\Spec(S)$.	Let $T \coloneqq S[h_1, \ldots, h_n]_{(s)}$ and define $A \coloneqq T[x]/(P_S)$. Let $B$ be the normalization of $A$. Now, letting $Q \coloneqq B/A$ as an $A$-module and $T$-module,
	\begin{equation*}
		\ord \Disc(P_S) = \ord \Disc(A/T) = 2 \ell_T(Q) + \ord \Disc(B/T).
	\end{equation*}
	If $\mathrm{char(\kk)} = 0$, the second summand vanishes because $B$ is étale over $T$. In positive characteristic $p > d$, since $A/T$ has degree $d$, every ramification index is at most $d$ and hence coprime to $p$, so the ramification is tame. After adjoining to $S$ a $d!$-th root $t$ of a uniformizer $s$ of $S$ and base changing to $T' \coloneqq T[t]$, Abhyankar's lemma shows that the normalization $B'$ of $A' \coloneqq A \otimes_T T'$ is étale over $T'$, so $\ord \Disc(B'/T') = 0$. Hence,
	\begin{equation*}
		d! \ord \Disc(A/T) = \ord \Disc(A'/T') = 2 \ell_{T'}(B'/A').
	\end{equation*}
	Finally, by \cite[Appendix~A]{fulton:intersection}, letting $Q' \coloneqq B'/A'$ as an $A'$-module and $T'$-module,
	\begin{equation*}
		\ell_{T'}(B'/A') = \sum_i \ell_{A'_{\mathfrak{p}_i}}(Q'_{\mathfrak{p}_i}) \deg(g_i),
	\end{equation*}
	where $g_i$ are the irreducible factors of $P_{S'}$ after reduction modulo $t$ and $\mathfrak{p}_i$ is the maximal ideal of $A'$ corresponding to $g_i$. The last formula is independent of the structure of $A'$ as a $T'$-module, and hence of $v$, concluding the proof.
\end{proof}

From this point on, we may entirely forget about the lines defining the original enumerative problem.

Let $R$ now denote an arbitrary $\kk$-algebra or sheaf of $\kk$-algebras. Later on, $R$ will be the structure sheaf of a (Zariski-open or étale) chart of some iterated smooth weighted blow-up $X_i$ of $X_0$ that has been constructed explicitly at that stage. For such a chart, we will define a homogeneous element $F \in R[h_1, \ldots, h_n][X]$; here $X, h_1, \ldots, h_n$ all have degree~$1$ and the coefficients in $R$ have degree~$0$. The significance of $F$ is threefold: For one, its univariate discriminant as a polynomial in $X$ has a content ideal in $R$ that coincides with the controlled transform of the base ideal $\mathcal{I}_d$ in $X_i$, sometimes up to powers of the parameters defining certain intermediate exceptional divisors. Secondly, $F$ gives a map from the local chart to the space of degree $d$ forms $\kk[h_1, \ldots, h_n, X]_d$ which will be used to obtain local systems of parameters for the chart in a way that the vanishing of a subset of them defines the next blow-up center and proves its smoothness. Thirdly, $F$ will predict the weights of the local parameters cutting out this center and hence gives rise to the weight filtration defining the next weighted blow-up, see below for definitions.

Before doing any blow-up, we may go back to $R = \O_{X_0^v}$ and define
\begin{equation}\label{eq:F_0}
	F_0 \coloneqq X^d + \sum_{i = 2}^d X^{d-i} A_i \in R[h_1, \ldots h_n][X]
\end{equation}
in deliberate resemblance of \eqref{eq:F_0Preliminary}. Let us note that the non-constant coefficients of $F_0$ in $X, h_1, \ldots, h_n$ are part of a system of parameters on all of $X_0^v$. They can be completed to a complete system of parameters, globally on $X_0^v$, by adding the $n$ coefficients of $h \in H \otimes \O_H$ (which are also the $n$ non-constant coefficients of $L$). We will later denote by $F_i$ a certain modification of the pullback of $F_0$ to a chart of $X_i$.

\begin{lemma}\label{lemma:QuadraticCluster}
	Let $S$ be a complete DVR with maximal ideal $\mm$, residue field $K$ of characteristic $\neq 2$ and valuation $\nu$. Let $f \in S[X]$ be a polynomial of degree $\geq 2$ whose reduction $\bar{f} \in K[X]$ has a root $\alpha \in K$ of multiplicity exactly $2$. Then there is a factorization $f = pg$ in $S[X]$ with $p$ monic of degree $2$ such that $\bar{p} = (X-\alpha)^2$. In particular, $\nu(\Disc(f)) = \nu(\Disc(p)) + \nu(\Disc(g))$. Moreover, if $a \in A$ is any lift of $\alpha$ and $m$ is such that $\nu(f(a)) \geq m$ and $2 \nu(f'(a)) \geq m$, then $\nu(\Disc(p)) \geq m$ with equality if and only if $\nu(f'(a)^2 - 2f(a) f''(a)) = m$.
\end{lemma}

\begin{proof}
	By assumption, $\bar{f} = (X-\alpha)^2 \bar{g}$ for some $\bar{g} \in K[X]$. By Hensel's lemma, this factorization lifts uniquely to a factorization $f = pg$ with $p$ monic of degree $2$ and $\bar{p} = (X-\alpha)^2$. The equality of valuations follows from the identity $\Disc(pg) = u \Disc(p) \Disc(g) \mathrm{Res}(p,g)$ for some unit $u \in S^\times$ since $p$ and $g$ are coprime. For the remaining assertion, we write $p(a+Z) = c + bZ + Z^2$, $b,c \in \mm$, and $g(a+Z) = g_0 + g_1 Z + g_2 Z^2 + \ldots$. Since $\alpha$ is a root of multiplicity exactly $2$, we have $g_0 \in S^\times$. Computing the first three coefficients in the identity $f(a+Z) = p(a+Z) g(a+Z)$ gives
	\begin{align*}
		f(a) &= g_0 c, \\
		f'(a) &= g_0 b + g_1 c, \\
		f''(a) &= 2(g_0 + g_1 b + g_2c),
	\end{align*}
	where derivatives are taken with respect to $Z$.
	Since $g_0$ is a unit, our assumptions imply $\nu(c) \geq m$ and $2 \nu(b) \geq m$. In particular, $\nu(b^2-4c) \geq m$. The final statement follows from
	\begin{equation*}
		f'(a)^2 - 2f(a) f''(a) \equiv g_0^2(b^2 - 4c) \pmod {\mm^{m+1}}.\qedhere
	\end{equation*}
\end{proof}

\begin{definition}\label{defn:contributionToDisc}
	In the situation of Lemma~\ref{lemma:QuadraticCluster}, we call $\Disc(p)$ the \emph{contribution of $\alpha$ to $\Disc(f)$} and denote it by $\delta_\alpha(f)$.
\end{definition}

We also introduce the following notation in the setting of Lemma~\ref{lemma:QuadraticCluster}: If $f \in S[X]$ has valuation $\nu(f) \geq m$, i.e., the minimum valuation of the coefficients of $f$ is $\geq m$, we set
\begin{equation*}
	[f]_m \coloneqq \overline{\pi^{-m} f} \in K[X].
\end{equation*}
If $m = \nu(f)$, this can be viewed as the $\nu$-initial form of $f$.

\subsection{Weighted blow-ups and gluing}
For a general treatment of weighted blow-ups and applications, see, e.g., \cite{QuekRydh,Abramovich,WlodarczykFunctorial}. We will only need the following setup. Let $X$ be a smooth variety. A \emph{weighted smooth center} on $X$ is a descending multiplicative filtration of ideal sheaves $\mathcal{I}_\bullet$ that is locally of the form
\begin{equation*}
	\mathcal{I}_k = (\prod_{i = 1}^c x_i^{e_i} : \sum_i e_i w_i \geq k),
\end{equation*}
where $x_1, \ldots, x_c$ form part of a regular system of parameters on the neighborhood in $X$ and each $w_i$ is a strictly positive integer called the \emph{weight} of $x_i$; the $w_i$ must be the same for all $k \geq 0$. Such a filtration is clearly multiplicative in the sense that $\mathcal{I}_k \mathcal{I}_{k'} \subseteq \mathcal{I}_{k+k'}$ and satisfies $\mathcal{I}_0 = \O_X$. A weighted smooth center will simply be called a center in this paper. By abuse of notation, we will denote a center simply by the smooth subscheme $Z \subseteq X$ defined by $\mathcal{I}_1$, suppressing the filtration. Extending the filtration trivially to negative degrees by $\mathcal{I}_k \coloneqq \O_X$ for all $k < 0$, we consider the extended Rees algebra
\begin{equation*}
	\mathcal{R} \coloneqq \bigoplus_{k \in \ZZ} \mathcal{I}_k t^{-k} \subseteq \O_X[t,t^{-1}].
\end{equation*}
Let $\mathcal{R}_+ \coloneqq \bigoplus_{k \geq 1} \mathcal{R}_k$ be the irrelevant ideal and set $\widetilde{X} \coloneqq \Spec(\mathcal{R}) \setminus V(\mathcal{R}_+)$. The morphism $\widetilde{X} \rightarrow X$ is locally given by the substitutions $x_i = t^{w_i} y_i$, and the irrelevant ideal is locally $(y_1, \ldots, y_c)$. Moreover, $t, y_1, \ldots, y_c$ form part of a regular system of parameters on $\widetilde{X}$. To wit, if $X = \Spec(A[x_1,\ldots, x_c])$ is an affine space over $A$, then so is $\mathcal{R} \cong A[y_1, \ldots, y_c,t^{-1}]$. The grading on $\mathcal{R}$ induces a $\GG_m$-action on $\widetilde{X}$ acting on $(t,y_1,\ldots,y_c)$ with weight $(-1,w_1,\ldots,w_c)$. The actual weighted blow-up is not $\widetilde{X}$ but its geometric (or stacky) quotient $\widetilde{X}/\GG_m = \Proj(\mathcal{R})$. It is useful to note that an iterated sequence of (stacky) weighted blow-ups may be constructed taking the accumulated torus quotient only at the very end. This allows us to effectively only deal with smooth schemes throughout, avoiding the language of stacks for essentially the entire geometric construction as well as the subtleties of having to deal with their usually singular coarse spaces. In addition, this mostly frees us from choosing blow-up charts for local computations -- of which there are many. The final intersection calculus will of course use the quotient. By fundamental results of Edidin--Graham \cite{EdidinGraham}, we may work with the equivariant rational Chow ring of either the quotient stack or its coarse space.

There is one issue that we will encounter repeatedly concerning the gluing of ideal filtrations that have only been defined on local charts in terms of certain expansions of a form~$F$ defined only on the chart. In order for this to give a globally well-defined weighted blow-up, these locally defined ideal filtrations need to glue on overlaps. This is taken care of by the following algebraic lemma.

\begin{lemma}\label{lemma:gluing}
Let $R$ be a commutative ring and $M$ a free $R$-module of finite rank. Let $F \in \Sym^d(M)$ and fix any $1 \leq m \leq d$. Assume $X, X' \in M$ are two elements element and $H, H' \subseteq E$ are two free submodules such that $M \cong RX \oplus H \cong RX' \oplus H'$. We may write $F$ uniquely as
\begin{equation*}
	F = X^d P_0 + X^{d-1} P_1 \cdots + P_d = X'^d P'_0 + X'^{d-1} P'_1 \cdots + P'_d
\end{equation*}
with $P_i \in \Sym^i(H)$, $P'_i \in \Sym^i(H')$. Let $J_i \coloneqq c(P_i)$ and $J'_i \coloneqq c(P'_i)$ be their content ideals, generated by the all coefficients of $P_i$ and $P'_i$, respectively, for all $i \geq m$. Assume that $J_m + J_{m+1} + \cdots + J_d = J'_m + J'_{m+1} + \cdots + J'_d$ and call this ideal $I$. Assume also that $\overline{X} = u \overline{X'} \in M/IM$ for some unit $u \in (R/I)^\times$. Give $J_i$ weight $i-m+1$ and define an ideal filtration of $I$ by
\begin{equation*}
	I_k \coloneqq \sum_{\sum_{i = m}^d e_i(i-m+1) \geq k} \prod_i J_i^{e_i}.
\end{equation*}
Let $I'_k$ be the analogous filtration defined instead with the $J_i'$. Then $I_k = I'_k$ for all~$k$.
\end{lemma}

\begin{proof}
	Let $S \coloneqq \Sym_R(M)$ and $r \coloneqq d-m+1$. The two filtrations agree because both agree with the unique smallest descending multiplicative ideal filtration $I''_k \subseteq R$ satisfying $I''_1 = I$ and
	\begin{equation*}
		F \in \sum_{k = 0}^{r} I''_k (X, I)^{r-k} \subseteq S,
	\end{equation*}
	noting that $(X,I) = (X',I)$ by our assumptions. Indeed,
	\begin{equation*}
		\sum_{k = 0}^{r} I''_k (X, I)^{r-k} = \sum_{k = 0}^{r} I''_k X^{r-k} S
	\end{equation*}
	by multiplicativity and because $I''_1 = I$. Since $S = \Sym_R(H)[X]$, the inclusion of $F$ in the latter ideal implies $c(P_i) \subseteq I''_{i-m+1}$ for all $m \leq i \leq d$ and so $I_k \subseteq I''_k$ for all $k$ whence $I_k = I''_k$ for all $k$ by minimality of $I''_k$.
\end{proof}

\section{Initial Principalization Steps}\label{section:initialPrincipalization}

\subsection{Veronese}
Let $Z_0 \coloneqq \{[L^d] : [L] \in \PP(V^\vee)\} \subseteq X_0$ denote the $d$-th Veronese subvariety. In the affine chart $X_0^v$, $Z_0$ is defined scheme-theoretically by sum of content ideals $\sum_{i = 2}^d c(A_i)$, where the $A_i$ are the coefficients of $F_0$ in \eqref{eq:F_0}. For a lighter notation, we will also write $A_2 = \cdots = A_d = 0$ or $(A_2, \ldots, A_d)$ for the same ideal and employ similar conventions from now on. Lemma~\ref{lemma:gluing} motivates the assignment of weight $i$ to all coefficients of $A_i$ and proves that the resulting ideal filtrations on the affine charts $X_0^v$ glue to a global one on all of $X_0$. Let $\pi_1 \colon X_1 \rightarrow X_0$ be the (unquotiented) weighted blow-up of $X_0$ along this ideal filtration. Let $t_1$ be the parameter defining the exceptional divisor. On $U \coloneqq \pi_1^{-1}(X_0^v)$, we have divided forms $a_i \in \O_U[h_1, \ldots, h_n]_i$ satisfying $t_1^i a_i = A_i$ for all $2 \leq i \leq d$. The irrelevant ideal is $(a_2, \ldots, a_d)$. Then $t_1$ together with the coefficients of $h, a_2, \ldots, a_d$ give a full regular system of parameters on all of $U \subseteq X_1$. Pulling back \eqref{eq:F_0} to $U$ gives
\begin{equation*}
	\pi^\ast(F_0) = X^d + \sum_{i = 2}^d t_1^i a_i X^{d-1}.
\end{equation*}
Under the map $\O_{X_1}[h_1, \ldots, h_n][X] \to \O_{X_1}[h_1, \ldots, h_n][X], \ X \mapsto t_1 X$, the pullback $\pi_1^\ast(F_0)$ is sent to $t_1^d F_1$, where
\begin{equation}\label{eq:F_1}
	F_1(X) \coloneqq X^d + \sum_{i = 2}^d a_i X^{d-1} \in \O_U[h_1,\ldots, h_n][X].
\end{equation}
Standard properties of the univariate discriminant show that
\begin{equation*}
	\pi_1^\ast \Disc_X(F_0) = \Disc_X(\pi_1^\ast(F_0)) = t_1^{-d(d-1)} \Disc_X(t_1^d F_1) = t_1^{d(d-1)} \Disc_X(F_1).
\end{equation*}
Hence, the controlled transform $\mathcal{I}^{(1)}_d$ of the base ideal $\mathcal{I}_d$ in $X_1$ is defined on $U$ by the content ideal of $\Disc_X(F_1)$, and the exceptional divisor $E_1 = V(t_1)$ has multiplicity exactly $d(d-1)$ in the pullback. In formulas, $\mathcal{I}_d \O_{X_1} = \mathcal{I}^{(1)}_d \O_{X_1}(-d(d-1)E_1)$. Note what this implies: If a point $p \in U$ lies in the support of the controlled transform $V(\mathcal{I}^{(1)}_d)$, then $F_1(p) \in \kk[h_1, \ldots, h_n][X]$ must be divisible by the square of some non-constant polynomial. But clearly, any such $F_1(p)$ lies in the proper transform of some factorization locus (hold the $a_i$ fixed and vary $t_1$). This means that there is no component of $V(\mathcal{I}^{(1)}_d)$ lying entirely in $E_1$. In fact, all components of $V(\mathcal{I}^{(1)}_d)$ intersect $E_1$ transversely. From now on, since $t_1$ does not appear in the formula for $F_1$, this parameter will never reappear in any of our considerations.

\subsection{Tangential Veronese}\label{subsection:tangentialVeronese}
Let $Z_1 \subseteq X_1$ be the proper transform of the locus $\{[L^{d-1}M] : [L], [M] \in \PP(V^\vee)\} \subseteq X_0$. Then $Z_1$ agrees with the locus of points where
\begin{equation*}
	F_1 = (X+k)^{d-1}(X-(d-1)k)
\end{equation*}
for $k \in H \setminus \{0\}$, using that $F_1$ has no $X^{d-1}$-term. Therefore, $Z_1$ is parametrized by $a_i = - (i-1) \binom{d}{i} k^i$ for all $i = 2, \ldots, d$ with $k \in H \otimes \O_{U \cap Z_1}$. This shows that $Z_1$ is smooth since $(a_2, \ldots, a_d)$ is the irrelevant ideal, i.e., $k$ is everywhere nonvanishing. On any affine open in $U$, still denoted $U$, we may choose any lift $\hat{k} = \hat{k}(a_2,\ldots,a_d) \in H \otimes \O_U$. Then $\hat{k}$ is some fixed regular expression in the $a_i$. We write
\begin{equation*}
	F_1(X - \hat{k}) = X^d - d \hat{k} X^{d-1} + q_2 X^{d-2} + \ldots +  q_d
\end{equation*}
with $q_i \in \Sym^i(H) \otimes \O_U$ given by
\begin{equation*}
	q_i = \sum_{j = 0}^i \binom{d-j}{i-j} (-\hat{k})^{i-j} a_j,
\end{equation*}
setting $a_1 \coloneqq 0$. Therefore, in a neighborhood of $Z_1 \cap U \subseteq U$, $Z_1 \cap U$ is defined by $q_2 = q_3 = \cdots = q_d = 0$. In a possibly smaller neighborhood $U'$ of a point of $Z_1$ where $F_1(X) = (X+k)^{d-1} (X-(d-1)k)$, $k \in H$, the coefficients of the $q_i$ form part of a system of parameters once we choose $q_2$ in a fixed complement $\mathcal{K}$ to $\hat{k} H \otimes \O_{U'}$ inside $\Sym^2(H) \otimes \O_{U'}$. Since we already know that $Z_1$ is smooth and its codimension equals the number of coefficients of the $q_i$ with $q_2$ confined to $\mathcal{K}$, this shows that these coefficients really define $Z_1$ scheme-theoretically on $U'$. In particular, the remaining coefficients of $X^{d-2}$ in the above expansion of $F_1(X-\hat{k})$ are contained in the ideal generated by the coefficients of the $q_i$ with $q_2$ confined to $\mathcal{K}$. Notably, the weighted ideal filtration can be defined \emph{without} confining $q_2$ to $\mathcal{K}$ (and without shrinking $U$ to $U'$). Lemma~\ref{lemma:gluing} therefore proves gluing once we have established that the filtrations do not depend on the choice of lift $\hat{k}$ of $k \in H \otimes \O_{Z_1 \cap U}$. But this is clear: If $\hat{k}'$ is another lift giving rise to coefficients $q_i' \in \Sym^i(H) \otimes \O_U$ for $F_1(X-\hat{k}')$, the difference $\hat{k} - \hat{k}'$ lies in $H \otimes \mathcal{I}_{Z_1 \cap U}$, so all coefficients have weight at least $1$ for either filtration. Expanding $F_1(X-\hat{k}') = F_1(X-\hat{k} + (\hat{k}-\hat{k}'))$ shows that $q_i$ and $q_i'$ are related in a triangular way, showing that their weight filtrations agree on all of $U$.

We can now assign weight $i-1$ to the coefficients of $q_i \in \Sym^i(H) \otimes \O_U$ for all $2 \leq i \leq d$. After the blow-up $\pi_2 \colon X_2 \rightarrow X_1$, write $q_i = t_2^{i-1} u_i$ for $2 \leq i \leq d$ on $\pi_2^{-1}(U)$. Let
\begin{equation}\label{eq:tildeF_2}
	\widetilde{F}_2(X) \coloneqq t_2^{-(d-1)} F_1(t_2 X - \hat{k}) = t_2 X^d - d \hat{k} X^{d-1} + u_2 X^{d-2} + \ldots + u_d.
\end{equation}
Since $q_2$ is not confined to a complement here, it is not true that the coefficients of $\widetilde{F}_2(X)$ form part of a system of local parameters for $X_2$. However, recall that the coefficients of $h \in H \otimes \O_U$ and $t_1$ complete the coefficients of the $a_i$ to a full system of local parameters on $X_1$ and do not appear in $F_1(X)$ or $\widetilde{F}_2(X)$. Pulling $h$ back to $X_2$, we define $k \coloneqq \pi_2^\ast(\hat{k}) - t_2 h \in H \otimes \O_{\pi_2^{-1}(U)}$. Let
\begin{equation}\label{eq:F_2}
	F_2(X) \coloneqq \widetilde{F}_2(X - h) = t_2 X^d - d k X^{d-1} + p_2 X^{d-2} + \ldots + p_d
\end{equation}
with $p_i \in \Sym^i(H) \otimes \O_{\pi_2^{-1}(U)}$. Here, it \emph{is} true that the coefficients of $F_2(X)$, i.e., $t_2, k, p_2, \ldots, p_d$, form part of a system of local parameters for $X_2$ on $\pi_2^{-1}(U)$, and adding $t_1$ to them gives a full system of local parameters. Equivalently, the map
\begin{equation}\label{eq:openImmersion}
	\pi_2^{-1}(U) \rightarrow \mathbb{A}^1 \times \Sym^d(\kk X \oplus H),
\end{equation}
sending a point to $(t_1, F_2(X))$ is an open embedding.
To see this, we first observe that $t_2^{d-1} F_2(X) = F_1(t_2 X - k)$. Comparing the coefficients of the powers of $X$, we iteratively obtain expressions for the $\pi_2^\ast(a_i)$ as polynomials in the coefficients of $F_2(X)$. For example,
\begin{align*}
	a_2 + \binom{d}{2} k^2 &= t_2 p_2, \\
	a_3 - (d-2)k a_2 - \binom{d}{3} k^3 &= t_2^2 p_3, \\
	&\cdots
\end{align*}
Setting $t_2 = 0$ in these formulas for the $a_i$ gives $a_i = -(i-1) \binom{d}{i} k^i$ for all $2 \leq i \leq d$. Since $\hat{k}$ is a regular expression in the $a_i$ that was fixed at the outset, this also gives us a formula for $\pi_2^\ast(\hat{k})$ in the coefficients of $F_2(X)$ that, upon setting $t_2 = 0$, specializes to $k$. Next, we set $h \coloneqq (k - \pi_2^\ast(\hat{k}))/t_2$ which is a regular expression even on $E_2$ because the numerator vanishes after setting $t_2 = 0$. Finally, translating back by $X \mapsto X + h$, we recover formulas for the $u_i$ in terms of $k$, $h$ and the $p_i$ via \eqref{eq:tildeF_2} and \eqref{eq:F_2}. This gives polynomial formulas for $(t_2, \hat{k}, u_i)$ in terms of $(t_2, k, p_i)$ and vice versa. These formulas are inverse to each other after inverting $t_2$ and hence everywhere. Next, equations \eqref{eq:tildeF_2} and \eqref{eq:F_2} show that
\begin{align*}
	\Disc(F_1(X)) &= t_2^{-d(d-1)} \Disc(F_1(t_2 X - \hat{k})) \\
	&= t_2^{(d-1)(d-2)} \Disc(t_2^{-(d-1)} F_1(t_2 X - \hat{k})) \\
	&= t_2^{(d-1)(d-2)} \Disc(F_2(X)).
\end{align*}
Finally, $F_2(X)$ is not divisible by a $(d-1)$-th power at any point $p$ of $X_2$. This is clear outside of $E_2$ where the claim reduces to the same claim for $F_1$ outside of $Z_1$. For a point in $E_2$ we have $t_2 = 0$ and hence $\hat{k} = k$ as well as $u_i = p_i$ for all $2 \leq i \leq d$. (This shows, more generally, that $t_2, p_2, \ldots, p_d$ cannot all vanish simultaneously.) If $F_2(X)|_p$ is divisible by a $(d-1)$-th power, then $F_2(X)|_p = -d k|_p(X+b)^{d-1}$ for some $b \in H$. In particular, $u_2|_p = -d (d-1) k|_p b$. But since we may locally choose $u_2$ in a complement to $kH$, this shows $u_2|_p = 0$ and hence $b = 0$, i.e., $u_i = 0$ for all $2 \leq i \leq d$, contradicting the irrelevant ideal. Moreover, $F_2|_p$ has degree $d$ in $X$ for all $p \in X_2 \setminus E_2$ and degree $d-1$ in $X$ for all $p \in E_2$ since then $k|_p \neq 0$. The support of the residual ideal $\mathcal{I}_d^{(2)}$ defined by $\mathcal{I}_d \O_{X_2} = \O_{X_2}(-d(d-1) E_1 - (d-1)(d-2) E_2) \mathcal{I}_d^{(2)}$ is the locus of points $p \in X_2$ where $F_2|_p$ is non-reduced, i.e., divisible by the square of some non-constant form. Set-theoretically this is of course the union of the proper transforms of the remaining factorization loci.

\begin{remark}
	Specializing to $d = 3$, the last paragraph implies that, after the weighted blow-ups of the Veronese followed by the tangential Veronese, we have $\mathcal{I}_3 \O_{X_2} = \O_{X_2}(-6 E_1 - 2 E_2)$, so the residual ideal $\mathcal{I}_3^{(2)} = \O_{X_2}$ is trivial, i.e., the principalization is complete for $d = 3$. This compares quite favorably to the five ordinary blow-ups needed in Aluffi's construction \cite{Aluffi:1990} and its subsequent generalization to arbitrary dimensions \cite{CompleteCubics,KretschmerThesis}.
\end{remark}

\section{Quartics}
We specialize to $d = 4$ and compute the residual ideal $\mathcal{I}^{(2)} \coloneqq \mathcal{I}^{(2)}_4$ defined by $\mathcal{I}_d \O_{X_2} = \O_{X_2}(-12 E_1 - 6 E_2) \mathcal{I}^{(2)}$ after the two weighted blow-ups above, up to integral closure. It turns out that $\overline{\mathcal{I}^{(2)}}$ is everywhere locally a monomial ideal in variables that form part of a system of regular parameters in the relevant chart. The explicit descriptions of these monomial ideals below dictate a short principalization sequence of five more blow-ups in explicit smooth centers, only one of which is weighted.

By Section~\ref{section:initialPrincipalization}, for a point $p$ in the support of $V(\mathcal{I}^{(2)}) \subseteq X_2$, we have that $F_2|_p$ is either the square of a quadric $Q|_p^2$ or of the form $L|_p^2 \cdot G|_p$ for some linear form $L|_p$ and quadric $G|_p$. Since $F_2|_p$ is not divisible by a triple-factor, $G|_p$ is not divisible by $L|_p$ in this case. These two cases overlap when $F_2|_p$ is of the form $L|_p^2 M|_p^2$ for two linear forms $L|_p$ and $M|_p$.

\subsection{Squares of quadrics}
Let $p \in X_2$ be such that $F_2|_p = Q|_p^2$ for some quadric $Q|_p \in \Sym^2(\kk X \oplus H)$. First of all, since $F_2|_p$ has degree at least $3$ in $X$ for every $p$, $Q|_p$ has degree exactly $2$ in $X$. Of course, this implies that $F_2|_p$ actually has degree $4$ in $X$, implying that $p \in X_2 \setminus E_2$, so the proper transform $Z_2 = \widetilde{\{Q^2\}} \subseteq X_2$ of the locus of squares of quadrics is disjoint from $E_2$ in $X_2$. In fact, this can already be seen on $X_1$: If the specialization of $F_1$ at some point of $X_1$ is both a square and has a triple factor, then it is a pure fourth power, contradicting the first irrelevant ideal.

Choosing a vector space complement $\mathcal{K}$ to $Q|_p \Sym^2(\kk X \oplus H)$ inside $\Sym^4(\kk X \oplus H)$, every quartic in $\Sym^4(\kk X \oplus H)$ in an étale neighborhood of $Q|_p$ can be uniquely written as $Q^2 + N$, $Q \in \Sym^2(\kk X \oplus H)$, $N \in \mathcal{K}$. The reason is that the map
\begin{equation*}
	\Sym^2(\kk X \oplus H) \times \mathcal{K} \rightarrow \Sym^4(\kk X \oplus H), \ (Q,N) \mapsto Q^2 + N
\end{equation*}
is étale near $(Q|_p,0)$: Its differential at that point is $2Q|_p \dot{Q} + \dot{N}$, and this vanishes if and only if $\dot{Q} = 0$ and $\dot{N} = 0$ by the choice of $\mathcal{K}$. The differential is therefore an isomorphism at the point, as desired. The locus of squares of quadrics is defined scheme-theoretically by $N = 0$ in this étale-local chart, and the coordinates of $N$ form part of a system of regular parameters there. By Subsection~\ref{subsection:tangentialVeronese}, pulling back the tautological sections corresponding to $Q$ and $N$, we obtain an étale neighborhood $\mathcal{U}$ of $p \in X_2$ and an expansion
\begin{equation}\label{eq:SquareNormalFormF_2}
	F_2(X) = Q^2 + N
\end{equation}
with $Q \in \Sym^2(\kk X \oplus H) \otimes \O_{\mathcal{U}}$ and $N \in \mathcal{K} \otimes \O_{\mathcal{U}}$. Moreover, the coefficients of $N$ form part of a system of regular parameters on $\mathcal{U}$ and $Z_2 \times_{X_2} \mathcal{U} \subseteq \mathcal{U}$ is defined by $c(N)$ scheme-theoretically.

We claim that, after possibly shrinking $\mathcal{U}$ around $p$, we have $\overline{\mathcal{I}^{(2)}} \O_{\mathcal{U}} = c(N)^2$ for the integral closure of the residual ideal.

For this, let $R$ be a DVR centered at $p$ with uniformizer $\pi$ and residue field $\kappa$. Let $S$ be the completion of $R[h_1, \ldots, h_n]_{(\pi)}$. Then $S$ is a complete DVR with the same uniformizer $\pi$. Its residue field is $K = \kappa(h_1, \ldots, h_n)$.
We pull back $F_2(X)$, $Q$ and $N$ to $S[X]$. Since $Q|_p$ is irreducible, we may replace $S$ by its degree~$2$ unramified extension $S[Z]/Q(Z)$ and $K$ by the induced residue field. Then both roots of $\bar{Q} = Q|_p$ lie in $K$, and of course both are simple. Let $\alpha \in K$ be one of the roots. Hensel's lemma gives a unique lift $a \in S$ of $\alpha$ with $Q(a) = 0$. This implies $F_2(a) = N(a)$ and, for the derivative in $X$, $F_2'(a) = N'(a)$. Let us set $m = \nu(N)$ (the minimum valuation of the coefficients of $N$). If $m = \infty$, then $N = 0$ in $S[X]$ and hence $\Disc_X(F_2) = \Disc_X(Q^2)$ vanishes identically, so both $\nu(c(N)^2) = \infty = \nu(\Disc(F_2)) = \nu(\mathcal{I}^{(2)})$. Otherwise, we may assume that $m \geq 1$ (since $\bar{N} = N|_p = 0$) is finite and $N \neq 0$. Recall the notation $[N]_m \coloneqq \pi^{-m} N \in S[X]$ from Section~\ref{section:Preliminaries}. Then $\overline{[N]}_m(\alpha) \neq 0$ because otherwise the minimal polynomial of $\alpha$, which is $Q|_p$, divides $ \overline{[N]}_m$ in $K[X]$. By Gauß's lemma, the divisibility already holds in $\kappa[h_1, \ldots, h_n][X]$ which is impossible since $[N]_m \in \mathcal{K} \otimes_\kk \kappa$ by the choice of $\mathcal{K}$. We obtain $\nu(F_2(a)) = \nu(N(a)) = m$ and $\nu(F_2'(a)) = \nu(N'(a)) \geq m$, because $\nu(a) \geq 0$ and the coefficients of $N'$ are integer multiples of coefficients of $N$. In particular, $\nu(F'(a)^2) \geq 2m > m$. Moreover, $F_2''(a) = Q'(a)^2 + N''(a)$, and $\overline{N''(a)} = 0$ since $m \geq 1$. Hence, $\overline{F_2''(a)} = \overline{Q'(a)}^2 = Q'|_p(\alpha)^2 \neq 0$. Hence, $\nu(F_2''(a)) = 0$ and so $\nu(2 F_2(a) F_2''(a)) = m$ (using $\mathrm{char}(\kk) \neq 2$). From Lemma~\ref{lemma:QuadraticCluster} we deduce $\nu(\mathcal{I}^{(2)}) = \nu(\Disc_X(F_2)) = 2m = \nu(c(N)^2)$. This proves the claim by the valuative criterion for integral closures.

\subsection{Double hyperplanes}\label{subsection:DoubleHyperplanes}
Let $p \in X_2$ be such that $F_2|_p = L|_p^2 \cdot G|_p$ for a linear form $L|_p \in \kk X \oplus H$ and a quadric $G|_p \in \Sym^2(\kk X \oplus H)$ not divisible by $L|_p$. Since $F|_p$ has degree at least $3$ in $X$, $L|_p$ must have a nonzero $X$-coefficient. Absorbing its leading coefficient into $G|_p$, we may assume $L|_p = X + h|_p$ with $h|_p \in H$. The fact that $G|_p$ is not divisible by $L|_p$ is equivalent to $G|_p(-h|_p) \neq 0$. We may choose a decomposition $H = \kk Y \oplus W$ such that $G(-h|_p) = Y^2 + C_2|_p$ with $C_2|_p \in \Sym^2(W)$. Then $G|_p - Y^2 - C_2|_p$ is divisible by $L|_p$, and absorbing the mixed factor $Y L|_p$ into a square, we may uniquely write $G|_p$ as
\begin{equation*}
	G|_p = M|_p^2 + C_2|_p + L|_p C_1|_p + C_0|_p L|_p^2
\end{equation*}
with $M|_p \coloneqq Y + \beta|_p L|_p$, $C_1|_p \in W$ and $\beta|_p, C_0|_p \in \kk$.

We claim that, in an étale neighborhood $\mathcal{U}$ of $p$, $F_2$ may be uniquely written as
\begin{equation}\label{eq:SimultaneousNormalFormF_2}
	F_2(X) = (LM + P)^2 + D(M) + L C_3 + L^2 C_2 + L^3 C_1 + L^4 C_0,
\end{equation}
where
\begin{alignat*}{2}
	L &= X + h, \quad &&h \in H \otimes \O_{\mathcal{U}}, \\
	M &= \beta L + y, \quad &&y \in H \otimes \O_{\mathcal{U}}, \quad \beta \in \O_{\mathcal{U}}, \\
	D(Z) &= \sum_{i = 0}^4 B_i Z^{4-i}, \quad &&B_i \in \Sym^i(W) \otimes \O_{\mathcal{U}},
\end{alignat*}
and
\begin{align*}
	C_3 &\in \Sym^3(W) \otimes \O_{\mathcal{U}},\\
	P, C_2 &\in \Sym^2(W) \otimes \O_{\mathcal{U}},\\
	C_1 &\in W \otimes \O_{\mathcal{U}},\\
	C_0 &\in \O_{\mathcal{U}}
\end{align*}
such that $C_0$, $C_1$, $C_2$, $\beta$, and $y$ specialize to the previously introduced $C_0|_p$, $C_1|_p$, $C_2|_p$, $\beta|_p$, and $Y$ at $p$, and $P|_p = D|_p = C_3|_p = 0$. Moreover, we claim that the coefficients of all the introduced forms and parameters make up a system of regular parameters on $\mathcal{U}$ (discarding $t_1$ as always).

By the results of Subsection~\ref{subsection:tangentialVeronese}, this claim reduces to the analogous claim on a neighborhood of $L|_p^2 \cdot G|_p$ in the usual space of quartics $\Sym^4(\kk X \oplus H)$ over $\kk$ where it follows from showing that the Jacobian matrix of the parametrization
\begin{equation*}
	(L,M,P,D,C_3,C_2,C_1,C_0) \mapsto F_2
\end{equation*}
is an isomorphism at $L|_p^2 \cdot G|_p$. This in turn follows from the chosen frames and a computation: Note that $L|_p$, $M|_p = Y + \beta_p L|_p$ and $W$ form a local frame of $\kk X \oplus H$. Since the dimensions of source and target of the parametrization map agree, it suffices to show that the Jacobian matrix at $L|_p^2 \cdot G|_p$ is injective. Now, taking the derivative of the above expression for $F_2$ at $L|_p^2 \cdot G|_p$ in the direction $(\dot{h},\dot{M},\dot{P},\dot{D},\dot{C_3},\dot{C_2},\dot{C_1},\dot{C_0})$ gives, after reducing modulo $L|_p$, that $\dot{D}(y|_p) = \dot{D}(Y) = 0$. Since the coefficients of $D$ are confined to $\Sym(W)$, this proves $\dot{D} = 0$. Hence, the derivative is divisible by $L|_p$. Dividing by $L|_p$ and reducing the result modulo $L|_p$ again yields
\begin{equation*}
	2 \dot{h} Y^2 + \dot{h} C_2|_p + 2Y \dot{P} + \dot{C_3} = 0.
\end{equation*} 
Since $C_2|_p$, $\dot{P}$ and $\dot{C_3}$ are all confined to $\Sym(W)$, the last three summands only involve terms that are constant or linear in $Y$. This shows $\dot{h} = 0$ and then $\dot{P} = \dot{C_3} = 0$ as well. This shows that the original derivative is divisible by $L|_p^2$. Dividing by this factor gives
\begin{equation*}
	2 M|_p \dot{M} + \dot{C_2} + L|_p \dot{C_1} + L|_p^2 \dot{C_0} = 0.
\end{equation*}
Reducing modulo $L|_p$ once more turns $M|_p$ into $Y$ which then must divide $\dot{C_2}$. Since $C_2 \in \Sym^2(W)$, this shows $\dot{C_2} = 0$ and hence also $\dot{M} = 0$. After this, $\dot{C_1} = \dot{C_0} = 0$ follow immediately, proving the desired injectivity.

Next, we consider the incidence
\begin{equation*}
	\mathcal{Z} \coloneqq \{(q,[\Lambda]) \colon \Lambda|_q^2 \mid F_2|_q\} \subseteq \mathcal{U} \times \PP(\kk X \oplus H)
\end{equation*}
in a neighborhood of $(p,[L|_p])$. Write $\Lambda \in (\kk X \oplus H) \otimes \O_{\mathcal{Z}}$ also for the universal linear form restricted to that incidence. Since $[\Lambda|_p] = [L|_p]$, shrinking $\mathcal{U}$ around $p$ if necessary we can scale by a unit and assume that $\Lambda = L - B$ with $B = aM + w \in \O_{\mathcal{Z}}M \oplus (W \otimes \O_{\mathcal{Z}})$. In particular, $a|_p = 0$ and $w|_p = 0$. Since $L$, $M$, $W$ form a local frame of $(\kk X \oplus H) \otimes \O_{\mathcal{Z}}$, the same is then true for $\Lambda$, $M$ and $W$. The divisibility $\Lambda^2 \ | \ F_2|_{\mathcal{Z}}$ hence implies that, substituting $\Lambda + B$ for $L$ in the expression \eqref{eq:SimultaneousNormalFormF_2} for $F_2|_{\mathcal{Z}}$, the linear and constant terms in $\Lambda$ must vanish. The coefficient in $\Lambda$ is exactly
\begin{equation*}
	2M(P + BM) + C_3 + 2BC_2 + 3B^2 C_1 + 4B^3 C_0 = 0.
\end{equation*}
Equivalently,
\begin{equation*}
	B(2M^2 + 2C_2 + 3B C_1 + 4B^2 C_0) = -(C_3 + 2MP).
\end{equation*}
The second factor on the left is quadratic in $M$ with leading coefficient $2 + 4a^2 C_0$ which is invertible after possibly shrinking the neighborhood of $(p,[L|_p])$ because $a|_p = 0$. Since the right side of the last equation is linear in $M$, this implies $B = 0$ on all of the current neighborhood of $(p, [L|_p]) \in \mathcal{Z}$. But this means that $\Lambda = L$ on this neighborhood in $\mathcal{Z}$. In other words, the unique branch of the proper transform in $X_2$ of $\{L^2Q\} \subseteq X_0$ that allows arbitrary variation of $L|_p$ near $p$ is scheme-theoretically defined by the condition $L^2 \mid F_2$ in \eqref{eq:SimultaneousNormalFormF_2}, i.e., by $P = D = C_3 = 0$ (in the sense of content ideals) on the étale chart $\mathcal{U} \rightarrow X_2$. In particular, the proper transform is smooth.

\subsection{The overlap}
Let $p \in X_2$ with $F_2|_p = L|_p^2 M|_p^2$. Here, in the notation of the last subsection, $C_2|_p = C_1|_p = C_0|_p = 0$ and \eqref{eq:SimultaneousNormalFormF_2} is a refinement of \eqref{eq:SquareNormalFormF_2} with $Q = LM + P$ and $N = D(M) + LC_3 + L^2 C_2 + L^3 C_1 + L^4 C_0$. In particular, the proper transform of the square locus is scheme-theoretically defined by $c(N) = (c(D), c(C_3), c(C_2), c(C_1), C_0)$ in an étale neighborhood of $p$.

\subsection{The residual ideal near a double hyperplane}
We return to the notation of Subsection~\ref{subsection:DoubleHyperplanes}. Let $p \in X_2$ such that $F_2|_p = L|_p^2 \cdot G|_p$ and $L = X + h$, $h \in H \otimes \O_{\mathcal{U}}$. In the expansion \eqref{eq:SimultaneousNormalFormF_2}, we define
\begin{equation}\label{eq:J_L}
	J_L \coloneqq (c(D), c(C_3)^2, c(P) c(C_3), c(P)^2 c(C_2), c(P)^3 c(C_1), c(P)^4 C_0).
\end{equation}
Let $R$ be any DVR centered at $p$ with uniformizer $\pi$, residue field $\kappa$ and valuation $\nu$. As before, we let $S$ be the DVR defined as the completion of $R[h_1,\ldots,h_n]_{(\pi)}$. It has the same uniformizer $\pi$, induced residue field $K = \kappa(h_1, \ldots, h_n)$ and an induced valuation $\nu$ that extends that of $R$ coefficientwise. We pull back $F_2(X)$ to $S[X]$. Then $-h|_p \in K$ is a root of the reduction $\overline{F_2(X)} \in K[X]$ of multiplicity exactly~$2$ because $G|_p$ is not divisible by $L|_p$. This puts us into the situation of Lemma~\ref{lemma:QuadraticCluster}. Recall the notation $\delta_\alpha(f)$ from Definition~\ref{defn:contributionToDisc}. The following is the central result of this section. 

\begin{proposition}\label{prop:contributionOfL^2}
	For $R$ and $S$ as above, we have
	\begin{equation*}
		\nu(\delta_{-h|_p}(F_2)) = \nu(J_L).
	\end{equation*}
\end{proposition}

When $G|_p$ is reduced, this implies that the integral closure of $\mathcal{I}^{(2)}$ equals that of $J_L$ in a neighborhood of $p$. When $G|_p = M|_p^2$, it implies that the integral closure of $\mathcal{I}^{(2)}$ equals that of $J_L J_M$ in a neighborhood of $p$, where $J_M$ is defined analogously to $J_L$ with the coefficients $B_i$ of $D(M)$ replaced by $C_i$ for $0 \leq i \leq 3$. In particular, Proposition~\ref{prop:contributionOfL^2} proves that the the integral closure of the residual ideal $\mathcal{I}^{(2)}$ is everywhere locally monomial in variables that form part of a system of regular parameters.

\begin{proof}[Proof of Proposition~\ref{prop:contributionOfL^2}]
	We set $\alpha \coloneqq -h|_p \in K$. Using \eqref{eq:SimultaneousNormalFormF_2}, we set $Q \coloneqq LM + P$ and consider its image in $S[X]$. Since $P|_p = D|_p = C_3|_p = 0$, we have $\bar{Q} = Q|_p = L|_p M|_p$. Then $\alpha$ is a simple root of $\bar{Q}$ since $Q|_p'(\alpha) = M|_p(\alpha) = Y \neq 0$. Hensel's lemma gives a unique lift $a \in S$ of $\alpha = -h|_p$ such that $Q(a) = 0$. Since $\overline{M(a)} = M|_p(\alpha) = Y$, $M(a)$ is a unit in $S$ and we set $u \coloneqq M(a)^{-1}$. Since
	\begin{equation*}
		0 = Q(a) = L(a) u^{-1} + P \in S,
	\end{equation*}
	we obtain $L(a) = -u P$. Plugging $a$ into $F_2$ yields
	\begin{equation}\label{eq:F_2(a)}
		F_2(a) = D(u^{-1}) - u P C_3 + u^2 P^2 C_2 - u^3 P^3 C_1 + u^4 P^4 C_0.
	\end{equation}
	Similarly, using $L' = 1$ and $M' = \beta$ for the derivatives in $X$, we get
	\begin{equation*}
		F_2'(a) = \beta D'(u^{-1}) + C_3 - 2 u P C_2 + 3 u^2 P^2 C_1 - 4 u^3 P^3 C_0.
	\end{equation*}
	Finally, the reduction of $F_2''(a)$ is $\overline{F_2''(a)} = F_2|_p''(\alpha)$, and we have
	\begin{equation*}
		F_2|_p = L|_p^2 \cdot G|_p = L|_p^2 (M|_p^2 + C_2|_p + L|_p C_1|_p + L|_p^2 C_0|_p).
	\end{equation*}
	Taking the second derivative in $X$ and plugging in $\alpha = -h|_p$ gives
	\begin{equation*}
		\overline{F_2''(a)} = 2(Y^2 + C_2|_p) \neq 0
	\end{equation*}
	in $K$. Let $m \coloneqq \nu(J_L)$. By definition,
	\begin{equation*}
		m = \min\{\nu(D), 2\nu(C_3), \nu(P) + \nu(C_3), 2\nu(P) + \nu(C_2), 3\nu(P) + \nu(C_1), 4\nu(P) + \nu(C_0)\}.
	\end{equation*}
	Then $m \geq 1$ because $\nu(P) > 0$, $\nu(D) > 0$, $\nu(C_3) > 0$ because $P$, $D$ and $C_3$ all vanish at $p$ and $R$ is centered at $p$. If $m = \infty$, then $D$ and $C_3$ must vanish identically in $S[X]$ and so must either $P$ or all three of $C_2$, $C_1$ and $C_0$. In the first case, $F_2(X) = L^2(M^2 + C_2 + LC_1 + L^2 C_0) \in S[X]$ has a double linear factor, in the second case $F_2(X) = (LM + P)^2 \in S[X]$ is a square. In both cases, $\delta_{\alpha}(F_2)$ vanishes identically, so its valuation is also $\infty$ and equality holds.
	Hence, we may assume that $m$ is finite. Clearly, every term in \eqref{eq:F_2(a)} has valuation at least $m$, so $\nu(F_2(a)) \geq m$. In the formula for $F'(a)$, we have $\nu(D'(u^{-1})) \geq m$ since $u^{-1} \in S$ is a unit and all coefficients of $D$ (and hence of $D'$) have valuation $\geq m$. By definition of $m$ we have
	\begin{gather*}
		2 \nu(C_3) \geq m,\\
		2 \nu(P C_2) = 2 \nu(P) + 2 \nu(C_2) = \nu(P^2) + 2 \nu(C_2) \geq \nu(P^2 C_2) \geq m,\\
		2 \nu(P^2 C_1) > \nu(P^3 C_1) \geq m,\\
		2 \nu(P^3 C_0) > \nu(P^4 C_0) \geq m.
	\end{gather*}
	In particular, $2\nu(F'(a)) \geq m$, so Lemma~\ref{lemma:QuadraticCluster} gives $\nu(\delta_{\alpha}(F_2(X))) \geq m$. We want to prove equality. Lemma~\ref{lemma:QuadraticCluster} shows that equality holds if and only if $[2F_2''(a) F_2(a) - F'(a)^2]_m \neq 0$. The above calculations shows that $[F_2'(a)^2]_m = [(C_3 - 2uPC_2)^2]_m$. Hence,
	\begin{equation*}
		[2F_2''(a) F_2(a) - F'(a)^2]_m = 4(Y^2 + C_2|_p) [F_2(a)]_m - [C_3^2 - 4 u P C_2 C_3 + 4 u^2 P^2 C_2^2]_m
	\end{equation*}
	Now we recall that $\bar{u} = \frac{1}{Y}$. Using this, the last expression becomes
	\begin{gather*}
		4(Y^2 + C_2|_p)\left( \sum_{i = 0}^4 [B_{4-i}]_m Y^i - \frac{[P C_3]_m}{Y} + \frac{[P^2 C_2]_m}{Y^2} - \frac{[P^3 C_1]_m}{Y^3} + \frac{[P^4 C_0]_m}{Y^4} \right) \\
		- [C_3^2]_m + \frac{4[P C_2 C_3]_m}{Y} - \frac{4[P^2 C_2^2]_m}{Y^2}.
	\end{gather*}
	If this is to vanish, every coefficient of each power of $Y$ must vanish individually. The term $- 4 C|_p \frac{[P C_3]_m}{Y}$ in the first line cancels the second term of the second line, and the term $4 C|_p \frac{[P^2 C_2]_m}{Y^2}$ in the first line cancels the last term of the second line. What remains is the expression
	\begin{gather*}
		4Y^2 \left( \sum_{i = 0}^4 [B_{4-i}]_m Y^i - \frac{[P C_3]_m}{Y} + \frac{[P^2 C_2]_m}{Y^2} - \frac{[P^3 C_1]_m}{Y^3} + \frac{[P^4 C_0]_m}{Y^4} \right) \\
		+ 4C_2|_p \left( \sum_{i = 0}^4 [B_{4-i}]_m Y^i - \frac{[P^3 C_1]_m}{Y^3} + \frac{[P^4 C_0]_m}{Y^4} \right) - [C_3^2]_m.
	\end{gather*}
	Assume this expression vanishes. Comparing powers of $Y$ starting from $Y^6$ shows first that all $[B_i]_m = 0$. Next, the coefficients of $Y$, $Y^{-1}$ and $Y^{-2}$ show vanishing of $[P C_3]_m$, $[P^3 C_1]_m$ and $[P^4 C_0]_m$. Only the constant term in $Y$ remains which is
	\begin{equation*}
		4[P^2 C_2]_m - [C_3^2]_m.
	\end{equation*}
	However, if both $P^2 C_2$ and $C_3^2$ have valuation exactly $m$, then their product has valuation exactly $2m$. However, since we have shown $[P C_3]_m = 0$, we have $\nu(P C_3) > m$, so $\nu(P^2 C_2 C_3^2) \geq \nu(P^2 C_3^2) = 2 \nu(P C_3) > 2m$, a contradiction. Hence, at least one of the two summands vanishes and hence so does the other. But now we have proved that every every summand of $J_L$ has valuation strictly bigger than $m$, a contradiction. Hence, $\delta_\alpha(F_2) = m$, as desired.
\end{proof}

\subsection{Blow-up of squares of quadrics}
Let $X_3$ be the ordinary blow-up of~$X_2$ along~$Z_2$, the smooth proper transform in $X_2$ of the locus $\{Q^2\} \subseteq X_0$ of squares of quadrics. Near a point $p \in Z_2$ where $F_2|_p$ is the square of an irreducible quadric, we have seen that $\overline{I^{(2)}} = c(N)^2$ where $N$ is as in \eqref{eq:SquareNormalFormF_2}. Since the ideal of $Z_2$ near $p$ is given by $c(N)$, the multiplicity of the exceptional divisor is $2$ and the residual ideal above a neighborhood of~$p$ is empty.

If $p \in Z_2$ is a point where $F_2|_p = L|_p^2 M|_p^2$, we use instead the local coordinates provided by \eqref{eq:SimultaneousNormalFormF_2}. We have seen that the equations defining $Z_2$ are $D = C_3 = C_2 = C_1 = C_0 = 0$ near $p$. In a neighborhood of the fiber above $p$ in $X_3$ we write $D = t_3 D'$ (i.e., $B_i = t_3 B_i'$ for all $0 \leq i \leq 4$) and $C_i = t_3 C_i'$ for $0 \leq i \leq 3$. The irrelevant ideal is $(D', C_0', C_1', C_2', C_3') = (B_0', B_1', B_2', B_3', B_4', C_0', C_1', C_2', C_3')$. Substituting these equations into \eqref{eq:J_L}, we obtain
\begin{equation}\label{eq:J_LinX_3}
	J_L \O_{X_3} = t_3 (D', t_3 C_3'^2, P C_3', P^2 C_2', P^3 C_1', P^4 C_0')
\end{equation}
and, analogously,
\begin{equation}\label{eq:J_MinX_3}
	J_M \O_{X_3} = t_3 (B_4', C_3', C_2', C_1', C_0', t_3 B_3'^2, P B_3', P^2 B_2', P^3 B_1', P^4 B_0').
\end{equation}
Importantly, after deleting the prefactor $t_3$ in both \eqref{eq:J_LinX_3} and \eqref{eq:J_MinX_3}, the resulting ideals $J'_L$ and $J'_M$ have disjoint vanishing sets. Indeed, the vanishing of the first implies $B_i' = 0$ for all $0 \leq i \leq 4$, and the vanishing of the second implies $C_i' = 0$ for all $0 \leq i \leq 3$, contradicting the irrelevant ideal.

The residual ideal $\mathcal{I}^{(3)} \subseteq \O_{X_3}$, defined by $\mathcal{I}^{(2)} \O_{X_3} = \O_{X_3}(-2 E_3) \mathcal{I}^{(3)}$, is supported only on the supports of $V(J'_L)$, $V(J'_M)$ and the proper transform $Z_3 \subseteq X_3$ of the locus $\{L^2 Q\} \subseteq X_0$ of quartics divisible by the square of a linear factor. In particular, in a suitable étale neighborhood of a support point $p \in V(\mathcal{I}^{(3)})$, the residual ideal $\mathcal{I}^{(3)}$ is given by
\begin{equation}\label{eq:J'_L}
	J'_L = (D', t_3 C_3'^2, P C_3', P^2 C_2', P^3 C_1', P^4 C_0')
\end{equation}
up to integral closure (or by $J'_M$ if $F_2|_{\pi_3(p)} = L|_p^2 M|_p^2$ but in this case the two vanishing schemes are disjoint and their equations symmetric, so we may restrict to $J'_L$ without loss of generality).

\subsection{Blow-up of double hyperplanes}
On $X_2$, the proper transform of the locus $\{L^2 Q\} \subseteq X_0$ of quartics divisible by the square of a linear factor was given by the equations $D = P = C_3 = 0$ in the local presentation of \eqref{eq:SimultaneousNormalFormF_2}. Its pullback to $X_3$ is therefore given by $(t_3 D', P, t_3 C_3')$ whence its proper transform $Z_3$ in $X_3$ is defined by $D' = P = C_3' = 0$. In particular, $Z_3 \subseteq X_3$ is smooth. We blow up $Z_3$ assigning weight $1$ to the coefficients of $P$ and $C_3'$ and weight $2$ to the coefficients of $D'$. The induced local weight filtration glues to a global one: Indeed, it can be checked that this filtration agrees with the global one given by $\overline{\mathcal{I}^{(3)} + \mathcal{I}_{Z_3}^2}^j$ in even degree $2j$ and by $\mathcal{I}_{Z_3} \cdot \overline{\mathcal{I}^{(3)} + \mathcal{I}_{Z_3}^2}^j$ in odd degree $2j+1$.

Let $X_4$ be the weighted blow-up of $X_3$ defined in this way. We have new local coordinates $D''$, $P'$ and $C_3''$ satisfying $D'' = t_4^2 D'$, $P' = t_4 P$, $C_3'' = t_4 C_3'$ in a neighborhood of the fiber above any point in $Z_3$. The irrelevant ideal is $(D'', P', C_3'')$. Substituting these equations into $J'_L$ gives
\begin{equation*}
	J'_L \O_{X_4} = t_4^2 (D'', t_3 C_3''^2, P' C_3'', P'^2 C_2', t_4 P'^3 C_1', t_4^2 P'^4 C_0')
\end{equation*}
Since $J'_L$ and $\mathcal{I}^{(3)}$ agree up to integral closure, this shows that $\mathcal{I}^{(3)} \O_{X_4} = \O_{X_4}(-2 E_4) \mathcal{I}^{(4)}$ and $\mathcal{I}^{(4)}$ agrees with
\begin{equation*}
(D'', t_3 C_3''^2, P' C_3'', P'^2 C_2', t_4 P'^3 C_1', t_4^2 P'^4 C_0')
\end{equation*}
up to integral closure. In particular, at every support point we have $D'' = 0$ and $P' C_3'' = 0$. Because of the irrelevant ideal, we have either $D'' = P' = 0$ and $C_3'' \neq 0$ or $D'' = C_3'' = 0$ and $P' \neq 0$. We denote the intersection of $V(\mathcal{I}^{(4)})$ with the first of these two possibilities by $\Sigma$ and the second one by $\mathcal{T}$. Clearly, $\Sigma \cap \mathcal{T} = \emptyset$.

\subsection{Blow-up of $\Sigma$}
Near $\Sigma$, since $c(C_3'')$ is the unit ideal, the residual ideal $\mathcal{I}^{(4)}$ agrees with
\begin{equation}\label{eq:residualNearSigma}
	(D'', t_3, P')
\end{equation}
up to integral closure. The latter visibly defines a smooth subscheme whose support equals $\Sigma$. In particular, $\Sigma$ is smooth and its ordinary blow-up principalizes $\mathcal{I}^{(4)}$ in a neighborhood of $\Sigma$. Letting $X_5$ be the ordinary blow-up of $X_4$ along $\Sigma$, this gives $\mathcal{I}^{(4)} \O_{X_5} = \O_{X_5}(-E_5) \mathcal{I}^{(5)}$ and $\mathcal{I}^{(5)} = \O_{X_5}$ in a neighborhood of $E_5$.

\subsection{Blow-up of $\mathcal{T}$}
Near $\mathcal{T}$, $\pi_5$ is an isomorphism, and since $c(P')$ is the unit ideal, $\mathcal{I}^{(5)}$ locally agrees with
\begin{equation}\label{eq:residualNearTau}
	(D'', C_3'', C_2', t_4 C_1', t_4^2 C_0').
\end{equation}
At every point of $V(\mathcal{I}^{(5)})$ in this neighborhood, $D'' = C_3'' = C_2' = 0$. This also implies $D' = C_3' = C_2' = 0$. By the irrelevant ideal after the blow-up of the locus of double hyperplanes, this means that at least one of $c(C_1')$ and $c(C_0')$ is the unit ideal locally. In any case, this forces $t_4 = 0$ in a neighborhood of $\mathcal{T}$. Therefore, local scheme-theoretic equations for $\mathcal{T}$ are given by $D'' = C_3'' = C_2' = t_4 = 0$. In particular, $\mathcal{T}$ is smooth. Let $X_6$ be the ordinary blow-up of $X_5$ along $\mathcal{T}$. We have the new coordinates $D'' = t_6 D'''$, $C_3'' = t_6 C_3'''$, $C_2' = t_6 C_2''$ and $t_4 = t_4' t_6$. The irrelevant ideal is $(D''', C_3''', C_2'', t_4')$. Plugging this into the residual ideal gives
\begin{equation*}
	t_6 (D''', C_3''', C_2'', t_4' C_1', t_4'^2 t_6 C_0'),
\end{equation*}
so $\mathcal{I}^{(5)} \O_{X_6} = \O_{X_6}(-E_6) \mathcal{I}^{(6)}$, and $\mathcal{I}^{(6)}$ agrees locally with
\begin{equation}\label{eq:residualAfterTau}
	(D''', C_3''', C_2'', t_4' C_1', t_4'^2 t_6 C_0') = (D''', C_3''', C_2'', C_1', t_6 C_0') = (D''', C_3''', C_2'', C_1', t_6)
\end{equation}
up to integral closure. The first equality follows from the new irrelevant ideal which shows that $t_4' \neq 0$ near the residual support. The second equality follows from the irrelevant ideal after the third blow-up of squares of quadrics because we have in particular $D' = C_3' = C_2' = C_1' = 0$ on the residual support, implying $C_0' \neq 0$ in a neighborhood. In particular, the residual support $\mathcal{R}$ is smooth.

\subsection{Blow-up of $\mathcal{R}$}
Let $X_7$ be the ordinary blow-up of $X_6$ along $\mathcal{R}$. This blow-up principalizes $\mathcal{I}^{(6)}$ everywhere and we have $\mathcal{I}^{(6)} \O_{X_7} = \O_{X_7}(-E_7)$.

\section{Characteristic Numbers}\label{section:CharacteristicNumbers}
Let $N_{d,n}(n_p,n_\ell)$ be the number of smooth degree $d$ hypersurfaces in $\PP^n$ passing through $n_p$ general points and tangent to $n_\ell$ general lines with $n_p + n_\ell = \binom{n+d}{d} - 1 = \dim \PP(\Sym^d(V^\vee))$.

\medskip
In order to state the characteristic numbers for smooth cubics, we define the following two rational functions for every $n \geq 2$:
\begin{gather*}
	A_n(x,y) \coloneqq \frac{(1-8x-2y)^{n+1} (1-6x-4y)^{n+1}}{(1-8x-4y)^2 (1-6x-3y)^{\binom{n+3}{3}}} \left( \frac{1-7x-3y}{1-6x-2y}\right)^{\binom{n+2}{2}}; \\
	B_n(x) \coloneqq \frac{(1-9x)^{n+1}}{(1-12x)(1-6x)^{\binom{n+3}{3}}} \left(\frac{1-8x}{1-6x} \right)^{\binom{n+2}{2}}.
\end{gather*}

\begin{theorem}[Cubics]
	The characteristic numbers for smooth cubics in $\PP^n$ are
	\begin{equation*}
		N_{3,n}(n_p,n_\ell) = 4^{n_\ell} - \delta_{n,n_p},
	\end{equation*}
	where
	\begin{align*}
		\delta_{n,n_p} &= 2^{\binom{n}{2}} \sum_{i = 0}^{n_p} 2^i \binom{n_p}{i} [x^{n-i} y^{n-n_p+i}](A_n(x,y)) \\
		&- 2^{\binom{n}{2}} 3^{n_p} [x^{n-n_p} y^n]\left(\frac{1-8x-4y}{1-6x-6y} A_n(x,y)\right) \\
		&+ 2^{\binom{n+2}{3}} 3^{\binom{n+1}{2}} [x^{n-n_p}](B_n(x)).
	\end{align*}
\end{theorem}

\begin{theorem}[Quartic Surfaces]
	The following are the characteristic numbers for smooth quartic surfaces in $\PP^3$:
	\begin{equation*}
		N_{4,3}(n_p,n_\ell) =
		\begin{cases}
			6^{34-n_p},                  & n_p \geq 13, \\
			131621703842041856,          & n_p = 12, \\
			789730223030736896,          & n_p = 11, \\
			4738381337110701056,         & n_p = 10, \\
			28430287968216481168,        & n_p = 9, \\
			170581725252808907240,       & n_p = 8, \\
			1023490256494627293780,      & n_p = 7, \\
			6140938544023790264500,      & n_p = 6, \\
			36845548188016616572584,     & n_p = 5, \\
			221071278417994585585772,    & n_p = 4, \\
			1326344215726993577689812,   & n_p = 3, \\
			7954750099549749645042872,   & n_p = 2, \\
			47636457441213407595922336,  & n_p = 1, \\
			283959067104886038488367696, & n_p = 0.
		\end{cases}
	\end{equation*}
\end{theorem}

\begin{theorem}[Plane Quintics]
	The following are the characteristic numbers for smooth plane quintics in $\PP^2$:
	\begin{equation*}
		N_{5,2}(n_p,n_\ell) =
		\begin{cases}
			8^{20 - n_p}, &n_p \geq 12,\\
			134215968, &n_p = 11,\\
			1073630544, &n_p = 10,\\
			8586071211, &n_p = 9,\\
			68622101347, &n_p = 8,\\
			547694817851, &n_p = 7,\\
			4358679265585, &n_p = 6,\\
			34491141681354, &n_p = 5,\\
			269901556098624, &n_p = 4,\\
			2068551884993544, &n_p = 3,\\
			15211281310862252, &n_p = 2,\\
			103686812205432592, &n_p = 1,\\
			629574026300903408, &n_p = 0.
		\end{cases}
	\end{equation*}
\end{theorem}

\bibliographystyle{amsalpha}
\bibliography{Weighted.bib}

@misc{KretschmerThesis,
  title = {Enumeration and sparsity in algebraic geometry},
  author = {Kretschmer, Andreas},
  year = {2024},
  url = {http://dx.doi.org/10.25673/116966},
  urn = {urn:nbn:de:gbv:ma9:1-1981185920-1189269},
  journal = {PhD Thesis, OvGU Magdeburg},
}

@article {EdidinGraham,
    AUTHOR = {Edidin, Dan and Graham, William},
     TITLE = {Equivariant intersection theory},
   JOURNAL = {Invent. Math.},
  FJOURNAL = {Inventiones Mathematicae},
    VOLUME = {131},
      YEAR = {1998},
    NUMBER = {3},
     PAGES = {595--634},
      ISSN = {0020-9910,1432-1297},
   MRCLASS = {14C17 (14F99)},
  MRNUMBER = {1614555},
MRREVIEWER = {Burt\ Totaro},
       DOI = {10.1007/s002220050214},
       URL = {https://doi.org/10.1007/s002220050214},
}

@article {WlodarczykFunctorial,
    AUTHOR = {W\l odarczyk, Jaros\l aw},
     TITLE = {Functorial resolution by torus actions},
   JOURNAL = {Pure Appl. Math. Q.},
  FJOURNAL = {Pure and Applied Mathematics Quarterly},
    VOLUME = {22},
      YEAR = {2026},
    NUMBER = {2},
     PAGES = {717--787},
      ISSN = {1558-8599,1558-8602},
   MRCLASS = {14E15 (14E05)},
  MRNUMBER = {5080301},
       DOI = {10.4310/pamq.260122023643},
       URL = {https://doi.org/10.4310/pamq.260122023643},
}

@unpublished{QuekRydh,
  author = {Quek, Ming Hao and Rydh, David},
  title  = {Weighted blow-ups},
  year   = {2022},
  note   = {Draft, March 29, 2022},
  url    = {https://davidrydh.se/papers/weighted-blowups20220329.pdf}
}

@article {Abramovich,
    AUTHOR = {Abramovich, Dan and Temkin, Michael and W\l odarczyk, Jaros\l
              aw},
     TITLE = {Functorial embedded resolution via weighted blowings up},
   JOURNAL = {Algebra Number Theory},
  FJOURNAL = {Algebra \& Number Theory},
    VOLUME = {18},
      YEAR = {2024},
    NUMBER = {8},
     PAGES = {1557--1587},
      ISSN = {1937-0652,1944-7833},
   MRCLASS = {14A20 (14E15 14M25)},
  MRNUMBER = {4856603},
MRREVIEWER = {Federico\ Scavia},
       DOI = {10.2140/ant.2024.18.1557},
       URL = {https://doi.org/10.2140/ant.2024.18.1557},
}

@book {HunekeSwanson,
    AUTHOR = {Huneke, Craig and Swanson, Irena},
     TITLE = {Integral closure of ideals, rings, and modules},
    SERIES = {London Mathematical Society Lecture Note Series},
    VOLUME = {336},
 PUBLISHER = {Cambridge University Press, Cambridge},
      YEAR = {2006},
     PAGES = {xiv+431},
      ISBN = {978-0-521-68860-4; 0-521-68860-4},
   MRCLASS = {13B22 (13A18 13A30 13A35 13H15 14A05)},
  MRNUMBER = {2266432},
MRREVIEWER = {Liam\ O'Carroll},
}

@article{Aluffi:1990,
  title={{The enumerative geometry of plane cubics. I. Smooth cubics}},
  author={Aluffi, Paolo},
  journal={Transactions of the American Mathematical Society},
  volume={317},
  number={2},
  pages={501--539},
  year={1990}
}

@article {Aluffi1992Two,
    AUTHOR = {Aluffi, Paolo},
     TITLE = {Two characteristic numbers for smooth plane curves of any
              degree},
   JOURNAL = {Trans. Amer. Math. Soc.},
  FJOURNAL = {Transactions of the American Mathematical Society},
    VOLUME = {329},
      YEAR = {1992},
    NUMBER = {1},
     PAGES = {73--96},
      ISSN = {0002-9947,1088-6850},
   MRCLASS = {14N10 (14C17)},
MRREVIEWER = {Gary\ P.\ Kennedy},
       DOI = {10.2307/2154077},
       URL = {https://doi.org/10.2307/2154077},
}

@book {bruns1998cohen,
    AUTHOR = {Bruns, Winfried and Herzog, J\"{u}rgen},
     TITLE = {Cohen--{M}acaulay rings},
    SERIES = {Cambridge Studies in Advanced Mathematics},
    VOLUME = {39},
 PUBLISHER = {Cambridge University Press, Cambridge},
      YEAR = {1993},
     PAGES = {xii+403},
      ISBN = {0-521-41068-1},
   MRCLASS = {13H10 (13-02)},
MRREVIEWER = {Matthew Miller},
}

@book {fulton:intersection,
    AUTHOR = {Fulton, William},
     TITLE = {Intersection theory},
    SERIES = {Results in
              Mathematics and Related Areas. 3rd Series. A Series of Modern
              Surveys in Mathematics},
    VOLUME = {2},
   EDITION = {Second},
 PUBLISHER = {Springer-Verlag, Berlin},
      YEAR = {1998},
     PAGES = {xiv+470},
   MRCLASS = {14C17 (14-02)},
       DOI = {10.1007/978-1-4612-1700-8},
       URL = {https://doi.org/10.1007/978-1-4612-1700-8}
}

@book {EisenbudHarris,
    AUTHOR = {Eisenbud, David and Harris, Joe},
     TITLE = {3264 and all that---a second course in algebraic geometry},
 PUBLISHER = {Cambridge University Press, Cambridge},
      YEAR = {2016},
     PAGES = {xiv+616},
      ISBN = {978-1-107-60272-4; 978-1-107-01708-5},
   MRCLASS = {14-01 (14C15 14M15 14N10)},
MRREVIEWER = {Arnaud\ Beauville},
       DOI = {10.1017/CBO9781139062046},
       URL = {https://doi.org/10.1017/CBO9781139062046},
}

@book{schubert1879kalkul,
  title={{Kalk{\"u}l der abz{\"a}hlenden Geometrie}},
  author={Schubert, Hermann},
  year={1879},
  publisher={BG Teubner}
}

@article{chasles1864determination,
  title={D\`etermination du nombre de sections coniques qui doivent toucher cinq courbes donne\'es d'ordre quelconque, ou satisfaire \`a diverses autres conditions},
  author={Chasles, Michel},
  journal={C.R. Acad. Sci. Paris},
  volume={58},
  pages={222--226},
  year={1864}
}

@article {Steiner1848FalseConics,
    AUTHOR = {Steiner, J.},
     TITLE = {9. {E}lementare {L}\"{o}sung einer geometrischen {A}ufgabe,
              und \"{u}ber einige damit in {B}eziehung stehende
              {E}igenschaften der {K}egelschnitte},
   JOURNAL = {J. Reine Angew. Math.},
  FJOURNAL = {Journal f\"{u}r die Reine und Angewandte Mathematik. [Crelle's
              Journal]},
    VOLUME = {37},
      YEAR = {1848},
     PAGES = {161--192b},
      ISSN = {0075-4102,1435-5345},
   MRCLASS = {99-04},
       DOI = {10.1515/crelle-1848-18483710},
       URL = {https://doi.org/10.1515/crelle-1848-18483710},
}

@incollection{vainsencher1982schubert,
  title={Schubert calculus for complete quadrics},
  author={Vainsencher, Israel},
  booktitle={Enumerative Geometry and Classical Algebraic Geometry},
  pages={199--235},
  year={1982},
  publisher={Springer}
}

@article{semple1948complete,
  title={On complete quadrics (I)},
  author={Semple, John},
  journal={Journal of the London Mathematical Society},
  volume={1},
  number={4},
  pages={258--267},
  year={1948},
  publisher={Wiley Online Library}
}

@article{aluffi1991some,
    AUTHOR = {Aluffi, Paolo},
     TITLE = {Some characteristic numbers for nodal and cuspidal plane
              curves of any degree},
   JOURNAL = {Manuscripta Math.},
  FJOURNAL = {Manuscripta Mathematica},
    VOLUME = {72},
      YEAR = {1991},
    NUMBER = {4},
     PAGES = {425--444},
      ISSN = {0025-2611},
   MRCLASS = {14N10 (14H45)},
MRREVIEWER = {Susan J. Colley},
       DOI = {10.1007/BF02568288},
       URL = {https://doi.org/10.1007/BF02568288},
}

@inproceedings{van1991characteristic,
  title={Characteristic numbers of plane curves},
  author={van Gastel, Leendert},
  booktitle={Enumerative Algebraic Geometry: Proceedings of the 1989 Zeuthen Symposium},
  volume={123},
  pages={259},
  year={1991},
  organization={American Mathematical Soc.}
}

@article {vakil1999characteristic,
    AUTHOR = {Vakil, Ravi},
     TITLE = {The characteristic numbers of quartic plane curves},
   JOURNAL = {Canad. J. Math.},
  FJOURNAL = {Canadian Journal of Mathematics. Journal Canadien de
              Math\'{e}matiques},
    VOLUME = {51},
      YEAR = {1999},
    NUMBER = {5},
     PAGES = {1089--1120},
      ISSN = {0008-414X},
   MRCLASS = {14N10 (14D22 14N15)},
MRREVIEWER = {Anders H. Berg},
       DOI = {10.4153/CJM-1999-048-1},
       URL = {https://doi.org/10.4153/CJM-1999-048-1},
}

@book{Gelfand1994Discriminants,
    AUTHOR = {Gelfand, Israel and Kapranov, Mikhail and Zelevinsky, Andrei},
     TITLE = {Discriminants, resultants, and multidimensional determinants},
    SERIES = {Mathematics: Theory \& Applications},
 PUBLISHER = {Birkh\"{a}user Boston, Inc., Boston, MA},
      YEAR = {1994},
     PAGES = {x+523},
      ISBN = {0-8176-3660-9},
   MRCLASS = {14N05 (13D25 14M25 15A69 33C70 52B20)},
MRREVIEWER = {I. Dolgachev},
       DOI = {10.1007/978-0-8176-4771-1},
       URL = {https://doi.org/10.1007/978-0-8176-4771-1},
}

@phdthesis{maillard1871recherches,
	title={Recherches des caract{\'e}ristiques des syst{\`e}mes {\'e}l{\'e}mentaires de courbes planes du troisi{\`e}me ordre},
	author={Maillard, Syn{\`e}re-Nicolas},
	year={1871},
	school={Imprimerie Cusset}
}

@Article{Zeuthen1872Cubics,
 Author = {Zeuthen, Hieronymus},
 Title = {D{\'e}terminations des caract{\'e}ristique des syst{\'e}mes {\'e}l{\'e}mentaires de cubiques.},
 FJournal = {Comptes Rendus Hebdomadaires des S{\'e}ances de l'Acad{\'e}mie des Sciences, Paris},
 Journal = {C. R. Acad. Sci., Paris},
 ISSN = {0001-4036},
 Volume = {74},
 Pages = {521--524},
 Year = {1872},
 zbMATH = {2719278},
 JFM = {04.0305.01}
}

@article{zeuthen1873almindelige,
  title = {{Almindelige Egenskaber ved Systemer af plane Kurver}},
  author ={Zeuthen, Hieronymus},
  journal = {Kongelige Danske Videnskabernes Selskabs Skrifter -- Naturvidenskabelig og Mathematisk},
  pages = {285--393},
  volume = {10},
  year = {1873}
}

@article{Sterz1986Beruehrungsvervollstaendigung,
author = {Sterz, Ulrich},
journal = {Beiträge zur Algebra und Geometrie},
pages = {91-108},
title = {{Berührungsvervollständigung für ebene Kurven dritter Ordnung. IV. Berührungsbedingungen}},
url = {http://eudml.org/doc/138328},
volume = {21},
year = {1986},
}

@article {aluffi1991enumerative,
    AUTHOR = {Aluffi, Paolo},
     TITLE = {The enumerative geometry of plane cubics. {II}. {N}odal and
              cuspidal cubics},
   JOURNAL = {Math. Ann.},
  FJOURNAL = {Mathematische Annalen},
    VOLUME = {289},
      YEAR = {1991},
    NUMBER = {4},
     PAGES = {543--572},
      ISSN = {0025-5831},
   MRCLASS = {14N10 (14C17)},
MRREVIEWER = {Susan J. Colley},
       DOI = {10.1007/BF01446588},
       URL = {https://doi.org/10.1007/BF01446588},
}

@inproceedings {kleiman1986cuspidal,
    AUTHOR = {Kleiman, Steven and Speiser, Robert},
     TITLE = {Enumerative geometry of cuspidal plane cubics},
 BOOKTITLE = {Proceedings of the 1984 {V}ancouver conference in algebraic
              geometry},
    SERIES = {CMS Conf. Proc.},
    VOLUME = {6},
     PAGES = {227--268},
 PUBLISHER = {Amer. Math. Soc., Providence, RI},
      YEAR = {1986},
      ISBN = {0-8218-6010-0},
   MRCLASS = {14N10},
MRREVIEWER = {Susan\ J.\ Colley},
}

@incollection {kleiman1988nodal,
    AUTHOR = {Kleiman, Steven and Speiser, Robert},
     TITLE = {Enumerative geometry of nodal plane cubics},
 BOOKTITLE = {Algebraic geometry ({S}undance, {UT}, 1986)},
    SERIES = {Lecture Notes in Math.},
    VOLUME = {1311},
     PAGES = {156--196},
 PUBLISHER = {Springer, Berlin},
      YEAR = {1988},
      ISBN = {3-540-19236-0},
   MRCLASS = {14N10 (14C17 14H45)},
MRREVIEWER = {Ragni\ Piene},
       DOI = {10.1007/BFb0082914},
       URL = {https://doi.org/10.1007/BFb0082914},
}

@incollection {kleiman1991smooth,
    AUTHOR = {Kleiman, Steven and Speiser, Robert},
     TITLE = {Enumerative geometry of nonsingular plane cubics},
 BOOKTITLE = {Algebraic geometry: {S}undance 1988},
    SERIES = {Contemp. Math.},
    VOLUME = {116},
     PAGES = {85--113},
 PUBLISHER = {Amer. Math. Soc., Providence, RI},
      YEAR = {1991},
      ISBN = {0-8218-5124-1},
   MRCLASS = {14N10 (14C17)},
MRREVIEWER = {Ragni\ Piene},
       DOI = {10.1090/conm/116/1108634},
       URL = {https://doi.org/10.1090/conm/116/1108634},
}

@article {Coskun2006Scrolls,
    AUTHOR = {Coskun, Izzet},
     TITLE = {Degenerations of surface scrolls and the {G}romov-{W}itten invariants of {G}rassmannians},
   JOURNAL = {J. Algebraic Geom.},
  FJOURNAL = {Journal of Algebraic Geometry},
    VOLUME = {15},
      YEAR = {2006},
    NUMBER = {2},
     PAGES = {223--284},
      ISSN = {1056-3911,1534-7486},
   MRCLASS = {14N10 (14J26 14M15 14N35)},
MRREVIEWER = {Fabio\ Perroni},
       DOI = {10.1090/S1056-3911-06-00426-7},
       URL = {https://doi.org/10.1090/S1056-3911-06-00426-7},
}

@article {Coskun2006DelPezzo,
    AUTHOR = {Coskun, Izzet},
     TITLE = {The enumerative geometry of {D}el {P}ezzo surfaces via degenerations},
   JOURNAL = {Amer. J. Math.},
  FJOURNAL = {American Journal of Mathematics},
    VOLUME = {128},
      YEAR = {2006},
    NUMBER = {3},
     PAGES = {751--786},
      ISSN = {0002-9327,1080-6377},
   MRCLASS = {14N10 (14J26 14N35)},
MRREVIEWER = {Susan\ J.\ Colley},
       URL = {http://muse.jhu.edu/journals/american_journal_of_mathematics/v128/128.3coskun.pdf},
}

@incollection {Fulton1983Enumeration,
    AUTHOR = {Fulton, William and Kleiman, Steven and MacPherson, Robert},
     TITLE = {About the enumeration of contacts},
 BOOKTITLE = {Algebraic geometry---open problems ({R}avello, 1982)},
    SERIES = {Lecture Notes in Math.},
    VOLUME = {997},
     PAGES = {156--196},
 PUBLISHER = {Springer, Berlin},
      YEAR = {1983},
   MRCLASS = {14N10},
MRREVIEWER = {Israel Vainsencher},
       DOI = {10.1007/BFb0061643},
       URL = {https://doi.org/10.1007/BFb0061643},
}

@article{CompleteCubics,
    AUTHOR = {Belotti, Mara and Danelon, Alessandro and Fevola, Claudia and Kretschmer, Andreas},
     TITLE = {The enumerative geometry of cubic hypersurfaces: point and line conditions},
   JOURNAL = {Collect. Math.},
      YEAR = {2023},
      NOTE = {\href{https://doi.org/10.1007/s13348-023-00401-z}{doi.org/10.1007/s13348-023-00401-z}}
}
\end{document}